\documentclass[11pt]{amsart}
\usepackage[T1]{fontenc}
\usepackage[utf8]{inputenc}
\usepackage{lmodern}
\usepackage[margin=24mm]{geometry}
\usepackage{amsmath,amssymb,amsthm}
\usepackage{microtype}
\usepackage{fancyvrb}
\usepackage[colorlinks=true,linkcolor=blue,citecolor=blue,urlcolor=blue]{hyperref}

\usepackage{algorithm}
\usepackage[noend]{algpseudocode}

\newtheorem{theorem}{Theorem}
\newtheorem{lemma}{Lemma}

\newcommand{\tr}{\operatorname{tr}}
\newcommand{\SL}{\operatorname{SL}}
\newcommand{\F}{\mathbb{F}}

\newcommand{\Z}{\mathbb{Z}}
\newcommand{\Mod}[1]{\ (\mathrm{mod}\ #1)}
\newcommand{\Hgrp}{H}                    
\newcommand{\inv}[1]{#1^{-1}}

\algrenewcommand\algorithmicrequire{\textbf{Input:}}
\algrenewcommand\algorithmicensure{\textbf{Output:}}
\algnewcommand\algorithmicassert{\textbf{assert}}
\algnewcommand\Assert{\State \algorithmicassert\ }
\algrenewcommand\algorithmiccomment[1]{\hfill\(\triangleright\)~{\small #1}}
\algnewcommand{\LineComment}[1]{\State \(\triangleright\)~{\small\itshape #1}}

\newtheorem{proposition}{Proposition}
\theoremstyle{remark}
\newtheorem{remark}[proposition]{Remark}

\hypersetup{
  pdftitle={Collision lengths for two matrix Cayley hashes},
  pdfsubject={Positive collision bounds, matrix growth, and undirected girth}
}

\author[]{Alexander Demin}
\address{Laboratoire d'informatique de l'{\'E}cole polytechnique, LIX, UMR 7161, CNRS, 1 rue Honor{\'e} d'Estienne d'Orves, 91120 Palaiseau, France}
\email{alexander.demin@lix.polytechnique.fr}

\author[]{Alexey Ovchinnikov}
\address{Department of Mathematics, Queens College, City University of New York, Queens, NY 11367}
\email{alexey.ovchinnikov@qc.cuny.edu}
\thanks{Research of the second and third authors was partially supported by a CUNY Institutional Research Grant Award.}

\author[]{Vladimir Shpilrain}
\address{Department of Mathematics, The City College of New York, New York, NY 10031}
\email{shpilrain@yahoo.com}

\title[Collision length bounds for two Cayley hash functions]{Bounds on the girth of the Cayley graph and\\
 minimum collision length for Cayley hash functions\\
based on matrices}

\begin{document}

\begin{abstract}
Cayley hash functions map binary strings to elements of a semigroup by evaluating the input as a product of designated semigroup generators. While this construction confers appealing structural and homomorphic properties, its collision resistance depends, in particular, on the absence of short relations between the generators. In this paper, we establish explicit lower bounds on collision lengths for two benchmark pairs of $2 \times 2$ matrices over the field $\F_p$ . We also establish new lower bounds on the girth of the Cayley graph of the group generated by these matrices. For 256-bit prime numbers $p$, we also establish upper bounds on collision lengths as well as on the girth of the Cayley graph. 
\end{abstract}

\maketitle

\section{Introduction}

Hash functions are efficient compression functions mapping variable-length inputs to fixed-length digests. In information security and cryptography, they serve as digital fingerprints to ensure data integrity. \emph{Cryptographic hash functions} provide the foundation for essential primitives, such as digital signatures and message authentication codes. To be viable, they must satisfy two fundamental security requirements:
\begin{enumerate}
    \item \emph{Collision resistance}: it must be computationally infeasible to locate distinct inputs $x \neq y$ satisfying $h(x) = h(y)$.
    \smallskip
    \item \emph{Preimage resistance}: given a target output $y$, it must be computationally infeasible to find any input $x$ such that $h(x) = y$.
\end{enumerate}

A key objective in provable cryptography is identifying concrete algebraic structures that rigorously meet (or provide strong evidence of meeting) these criteria.

One prominent paradigm uses a pair of generators, $A$ and $B$, within a semigroup $S$ to encode the bits `0' and `1', respectively. A bit string is then hashed by evaluating the corresponding word product over the semigroup; for example, the string $10010110$ evaluates to $BAABABBA$.

Evaluating such an expression corresponds to tracing a walk on the Cayley graph of the semigroup generated by $\{A, B\}$. Consequently, schemes of this type are called \emph{Cayley hash functions}. They were introduced in \cite{Zemor}, followed by \cite{TZ} and many other proposals, see \cite{survey} for a comprehensive survey. These functions offer practical advantages over standard designs (such as the SHA family), including intrinsic parallelism and homomorphic properties that provide useful additional functionalities \cite{champ}.

A natural question is whether these additional functionalities compromise collision resistance. Historically, cryptanalytic attacks against proposed Cayley hashes have been largely \emph{ad hoc}, exploiting specific structural symmetries in the selected generator pairs $(A, B)$. Recently, however, Slaughter \cite{Slaughter} showed that for any Cayley hash based on a pair of $2 \times 2$ matrices over a prime field $\F_p$, a collision of length $O(\log p)$ can be recovered in $O(\sqrt{p})$ time. A similar result was previously established by Mullan and Tsaban \cite{Mullan} for matrices over binary fields $\F_{2^m}$.

We also note that McKemmie \cite{McKemmie2} recently improved Slaughter's result for a particular pair of matrices $(A(2), B(2))$ (see below) by showing that a collision of length $O(\log p)$ for this pair can be found in time $O(p^{0.28})$.

While these are useful asymptotic results on collision length, explicit estimates are of great interest. In particular, the girth (i.e., the length of the shortest simple circuit) of the Cayley graph of groups generated by pairs of matrices $(A(k), B(k))$ over $\F_p$, where $A(k)= \begin{pmatrix} 1 & k\\ 0 & 1 \end{pmatrix}, ~B(k) = \begin{pmatrix} 1 & 0 \\ k & 1 \end{pmatrix}$, was studied by many authors including \cite{BG, BSV, H, Margulis}. While asymptotically, the girth of the Cayley graph in question is $O(\log p)$ (see e.g. \cite{Margulis}), actual bounds for the girth in any particular case are not easy to obtain.

In this paper, we establish explicit lower and upper bounds on the girth of the Cayley graph (both of the groups and of semigroups) generated by two benchmark pairs of matrices over the field $\F_p$:
\[
(A, B_+) = \left(\begin{pmatrix} 1 & 2 \\ 0 & 1 \end{pmatrix}, \begin{pmatrix} 1 & 0 \\ 2 & 1 \end{pmatrix}\right)
\quad\text{and}\quad
(A, B_-) = \left(\begin{pmatrix} 1 & 2 \\ 0 & 1 \end{pmatrix}, \begin{pmatrix} 1 & 0 \\ -2 & 1 \end{pmatrix}\right).
\]

We note that while the above two pairs of matrices generate two very different semigroups, they do generate the same group since $B_- = (B_+)^{-1}$. We give explicit lower and upper bounds on the girth $g$ of the corresponding Cayley graph for 256-bit numbers $p$. Our lower bounds are tighter than previously known ones \cite{BG}, \cite{BSV}, \cite{Margulis}. The best known lower bound on the girth $g$ of the Cayley graph of the group generated by $A$  and $B_+$  is due to Margulis \cite{Margulis}: $g \ge 2\log_{1+\sqrt{2}}(p) - 2\log_{1+\sqrt{2}}(2) -1.$ For a 256-bit $p$, this comes to $g \ge 400$. We slightly improve Margulis' lower bound to $g \ge 2\log_{1+\sqrt{2}}(p) +  2\log_{1+\sqrt{2}}(2)$, which gives  $g \ge 406$ for a 256-bit $p$ (Theorem \ref{thm:main}).

In the semigroup case (which is relevant to collision resistance of the relevant Cayley hash functions), it was shown in \cite{BSV} that if $u(A, B_+)=v(A, B_+)$ for some positive words $u$ and $v$, then the length of at least one of the $u$ and $v$ is over 203. Here we strengthen this by showing that the total length of $u$ and $v$ is at least 406 (Theorem \ref{thm:main}).

Recently, it was shown in \cite{Kuramitsu} that if $u(A, B_-)=v(A, B_-)$ for some positive words $u$ and $v$, then the length of at least one of the $u$ and $v$ is over 267. Our Theorem \ref{thm:main} strengthens this by claiming that the total length of $u$ and $v$ is at least 542.

As for upper bounds, it is interesting that they depend on $p$ (as expected), but for different $p$ of the same 256-bit length, upper bounds vary in a rather narrow range around 600. Thus, we know that the girth $g$ of the Cayley graph (at least for most values of a 256-bit $p$) is somewhere between 406 and 600+, but we still do not know the exact value of $g$ for any particular 256-bit number $p$.

\section{Definitions and Main Result}

Let $p$ be a prime.
Consider the following matrices:
\[
A = \begin{pmatrix} 1 & 2 \\ 0 & 1 \end{pmatrix}, \qquad
L = \begin{pmatrix} 1 & 0 \\ 2 & 1 \end{pmatrix}, \qquad
B_+ = L, \qquad
B_- = L^{-1} = \begin{pmatrix} 1 & 0 \\ -2 & 1 \end{pmatrix}.
\]

Let $\{a,b\}^*$ denote the free monoid of finite words over the alphabet $\{a,b\}$. For any word $w \in \{a,b\}^*$, let $|w|$ denote its length, write $w(A,B)$ for the matrix product obtained by replacing each $a$ by $A$ and each $b$ by $B$, in the order they appear, and define its evaluation modulo $p$ by
\[
h_+(w) = w(A, B_+) \bmod p,  \hskip 1cm  h_-(w) = w(A, B_-) \bmod p.
\]
The empty word is assigned length zero and evaluates to the identity matrix $I$.

The minimal \emph{total collision length} for the given $p$ and $A, B_{\pm}$ is defined as
\begin{equation}\label{eq:collision}
g_\pm = \min \{\, |u| + |v| : u, v \in \{a,b\}^*,\ u \neq v,\ h_\pm(u) = h_\pm(v) \,\}.
\end{equation}

The {\it girth} of the undirected Cayley graph associated with the group generated by $\{A^{\pm1}, L^{\pm1}\}$ modulo $p$ is defined as
\begin{equation}\label{eq:girth}
g = \min \{\ell \in \mathbb{N}: \exists s_1,\ldots,s_\ell\in \{A^{\pm1}, L^{\pm1}\}, ~s_1\cdots s_\ell\equiv I \bmod p ~\wedge~ s_{i+1}\ne s_i^{-1}\ \text{for }1\leqslant i<\ell\}.
\end{equation}
In other words, $g$ is the minimal length of a nonempty, {\it freely reduced group word} that evaluates to the identity matrix modulo $p$.

\begin{theorem}\label{thm:main}
Let $p \geqslant 7$ be a prime. Let
$\rho = 1+\sqrt{2}$ and $\eta = \sqrt{2+\sqrt{3}}$.
Then:
\[g_+ \geqslant g \geqslant \log_\rho(4p^2-3)
\]
and
\[
g_- \geqslant \log_\eta(2p^2-1).
\]

In particular, for $p = 2^{256}-36113$:

\medskip
\noindent {\bf (a)}
$406 \leqslant g_+ \leqslant 1532$ and
$542 \leqslant g_- \leqslant 1532$.
\medskip

\noindent {\bf (b)}
$406 \leqslant g \leqslant 578$.
\end{theorem}







The matrices studied in this paper were mentioned in Problems~9.1 and 9.2 in \cite{champ}; the distinction between ~\eqref{eq:collision} and~\eqref{eq:girth} was earlier investigated in \cite{BSV}. Theorem~\ref{thm:main} establishes tighter bounds for both metrics.

\section{Sanov's criterion}

Let $H$ denote the subgroup of $\SL_2(\Z)$ generated by $A$ and $L$.

\begin{lemma}[Sanov \cite{Sanov}]\label{lem:free}
A matrix in $\SL_2(\Z)$ belongs to the subgroup $H$ if and only if its diagonal entries are congruent to $1 \pmod 4$ and its off-diagonal entries are even. Furthermore, $H$ is freely generated by $\{A, L\}$.
\end{lemma}

\section{Lower bound on trace}\label{obstruction}


The goal of this section is to prove Lemma~\ref{lem:trace} with the following rationale behind it. A collision $h_{\pm}(u) = h_{\pm}(v)$ for $u\neq v$ with $u, v \in \{a,b\}^*$ is equivalent to $U \equiv V \bmod p$, where $U = u(A, B_{\pm})$ and $V = v(A, B_{\pm})$. The lemma then implies that the trace of $W = U V^{-1}$ must be large.

\begin{lemma}\label{lem:parabolic}
Let $W \in H \setminus \{I\}$ satisfy $\tr W = 2$ and $W \equiv I \pmod p$. Then any group word in the generators $\{A, L\}$ representing $W$ has length at least $p$.
\end{lemma}

\begin{proof}
Write $W = I + p N$, where $N$ is an integer matrix. The characteristic polynomial of $W$ is $(t-1)^2$, so $(W-I)^2=0$. Thus $N^2=0$, and the binomial formula gives \[ W = I + pN = (I+N)^p. \]

Note that $I+N$ belongs to $H$. Indeed, since $W\in H$ and $p$ is odd, $N=(W-I)/p$ has diagonal entries divisible by $4$ and even off-diagonal entries. Since $N^2=0$, both eigenvalues of $N$ are $0$, thus both eigenvalues of $I+N$ are $1$, so $\det(I+N)=1$. Thus $I+N\in H$ by Sanov's criterion (Lemma~\ref{lem:free}).

Let $r$ be the (nonempty) freely reduced word in $A^{\pm1},L^{\pm1}$ representing
$I+N$. Note $r=tvt^{-1}$, where $t$ is a word and $v$ is a (nonempty) word whose first and last characters are not inverses of each other. Note $r^p = t v^p t^{-1}$ is freely reduced. Thus the length of $r^p$ is $2|t|+p|v|\geqslant p$, and every word representing $W$ has at least this length.
\end{proof}

\begin{lemma}\label{lem:trace}
Let $W \in H$ be represented by a nonempty freely reduced group word of length $\ell < p$. If $W \equiv I \pmod p$, then
\begin{equation}\label{eq:tracebarrier}
|\tr W| \geqslant
\begin{cases}
4p^2 - 2, & \ell \text{ is even}, \\
8p^2 - 2, & \ell \text{ is odd}.
\end{cases}
\end{equation}
\end{lemma}

\begin{proof}
Applying Lemma~\ref{lem:free}, we write
\[
W = \begin{pmatrix} 1 + 4px & 2py \\ 2pz & 1 + 4pt \end{pmatrix}, \qquad x,y,z,t \in \Z.
\]
The condition $\det W = 1$ expands to $x + t + p(4xt - yz) = 0$. Thus,
\begin{equation}\label{eq:tracecongruence}
\tr W = 2 + 4p(x+t) = 2 + 4p^2 k, \quad\text{where } k = yz - 4xt \in \Z.
\end{equation}
Because $H$ is free and the word is nonempty, we have $W \neq I$. As $\ell<p$, Lemma~\ref{lem:parabolic} rules out $\tr W=2$, so $k\ne0$. Thus the claim follows for even $\ell$.

Now suppose $\ell$ is odd. Let $n_A$ and $n_L$ count the letters of types $A^{\pm1}$ and $L^{\pm1}$, respectively. We have $(I+2X)(I+2Y)\equiv I+2(X+Y)$ modulo $4$, so each letter of type $A^{\pm1}$
contributes $\pm2$ to the upper-right entry, and each letter of type
$L^{\pm1}$ contributes $\pm2$ to the lower-left entry. Therefore
\[
2py\equiv 2n_A\pmod4,\qquad 2pz\equiv 2n_L\pmod4.
\]
As $p$ is odd, $y$ and $z$ have the same parities as $n_A$ and $n_L$,
respectively. Since $n_A+n_L=\ell$ is odd, one of $n_A, n_L$ is even.
Thus $yz$ is even, and so is $k=yz-4xt$. Hence $|k|\geqslant2$, and the claim follows.
\end{proof}

\section{Upper bound on trace}

\begin{lemma}\label{lem:signed}
Let $\rho = 1 + \sqrt{2}$. Any group product $W$ of length $\ell$ in $\{A^{\pm1}, L^{\pm1}\}$ satisfies
\begin{equation*}\label{eq:signedgrowth}
|\tr W| \leqslant \rho^\ell + \rho^{-\ell}.
\end{equation*}
\end{lemma}

\begin{proof}
Each generator has Euclidean operator norm $\|A\|_2 = \|L\|_2 = \rho$. By submultiplicativity, the largest singular value $\sigma$ of $W$ satisfies $\sigma \leqslant \rho^\ell$. Because $\det W = 1$, the singular values are $\sigma$ and $\sigma^{-1}$.

Writing the singular value decomposition as $W = U \Sigma V^T$, the trace evaluates to $\tr W = \tr(\Sigma V^T U) = \sigma q_{11} + \sigma^{-1} q_{22}$ for the orthogonal matrix $Q = V^T U$. Because $|q_{11}|, |q_{22}| \leqslant 1$, we have $|\tr W| \leqslant \sigma + \sigma^{-1}$. Since the function $x + x^{-1}$ is monotonically increasing on $[1, \infty)$ and $\sigma \leqslant \rho^\ell$, the bound follows.
\end{proof}

\begin{lemma}\label{lem:growth}
Let $r = 2 + \sqrt{3}$, and let $\|M\|_F = \sqrt{\tr(M^T M)}$ denote the Frobenius norm. For every integer $n \geqslant 0$,
\begin{equation}\label{eq:exactgrowth}
F_n := \max_{w \in \{a,b\}^n} \|w(A, B_-)\|_F^2 = \frac{4}{3}(r^n + r^{-n}) - \frac{2}{3}(-1)^n \leqslant 2r^n.
\end{equation}
Consequently, if $U$ and $V$ are products of elements of $\{A, B_-\}$ of total length $\ell$, then
\begin{equation}\label{eq:positivegrowth}
|\tr(UV^{-1})| \leqslant 2\eta^\ell, \qquad\text{where } \eta = \sqrt{2+\sqrt{3}} < 2.
\end{equation}
\end{lemma}

\begin{proof}
Let $n \geqslant 0$ and $w \in \{a,b\}^n$ be arbitrary. Set $M = w(A, B_{-})$.

Write $M^TM=\bigl(\begin{smallmatrix}X&Z\\Z&Y\end{smallmatrix}\bigr)$
and set
\[
u=X+Y=\|M\|_F^2,\qquad s=X-Y+2Z,\qquad d=X-Y-2Z.
\]
Right multiplication of $M$ by $A$ or $B_-$ sends these coordinates to
\[
(u',s',d')=(3u+2\varepsilon s,\ d,\ -4\varepsilon u-3s),
\]
with $\varepsilon=1$ for $A$ and $\varepsilon=-1$ for $B_-$.
Thus, for either choice of $\varepsilon$, we have, coordinatewise,
\[
\begin{pmatrix}|u'|\\ |s'|\\ |d'|\end{pmatrix}
\leqslant
T\begin{pmatrix}|u|\\ |s|\\ |d|\end{pmatrix},
\qquad
T=\begin{pmatrix}3&2&0\\0&0&1\\4&3&0\end{pmatrix}.
\]
The equality is achieved for $\varepsilon$ such that $\varepsilon s=|s|$. Since $T$ has nonnegative entries, we may iterate this bound.
More precisely, starting from $n=0$ and
$M=I$, we multiply $n$ times from the right by either $A$ or $B_{-}$, and conclude that $F_n$ is the first coordinate of $T^n(2,0,0)^T$.

The characteristic polynomial of $T$ is
$(t+1)(t^2-4t+1)$. By Cayley--Hamilton theorem,
\[
F_{n+3}=3F_{n+2}+3F_{n+1}-F_n.
\]
The roots of the characteristic polynomial are $-1,r,r^{-1}$, so their linear combination
$\frac43(r^n+r^{-n})-\frac23(-1)^n$ satisfies the same recurrence. It agrees with $F_n$ at $n=0,1,2$, which proves the equality in \eqref{eq:exactgrowth}.

For the inequality, note that for $n\geqslant 1$ we have $r^{-n}<1$ and $r^n>3$, so
$
F_n\leqslant \tfrac43 r^n+2<2r^n.
$

Finally, let $m,n$ be the lengths of the words giving $U,V$.
Since $\det V=1$, we have $\|V^{-1}\|_F=\|V\|_F$. By the Cauchy–Schwarz inequality, we
therefore have
\[
|\tr(UV^{-1})|
\leqslant \|U\|_F\|V^{-1}\|_F
\leqslant \sqrt{F_mF_n}
\leqslant 2r^{(m+n)/2}
=2\eta^\ell. \qedhere
\]
\end{proof}

\section{Proof of Theorem~\ref{thm:main}}

\begin{proof}[Proof of Theorem~\ref{thm:main}]

Recall that $H$ denotes the subgroup of $\SL_2(\Z)$ generated by $A$ and $L$. Also recall that $\rho = 1+\sqrt{2}$ and $\eta = \sqrt{2+\sqrt{3}}$.

Note that for $p \geqslant 7$, both $\log_\rho(4p^2-3)$ and $\log_\eta(2p^2-1)$ are smaller than $p$.

{\bf Lower bound for $g$.}
Let $W \in H$ be represented by a nonempty reduced group word of length $\ell < p$. Assume, by way of contradiction, that $W \equiv I \pmod p$. Then Lemmas~\ref{lem:signed} and~\ref{lem:trace} give
\[
S_\ell := \rho^\ell+\rho^{-\ell}\geqslant |\tr W|\geqslant
\begin{cases}
4p^2-2, & \ell \text{ even},\\
8p^2-2, & \ell \text{ odd}.
\end{cases}
\]

We note that $S_\ell < 4p^2 - 2$ for $
\ell<\log_\rho(4p^2-3)$, which would cause a contradiction with the above. Hence $g \geqslant \log_\rho(4p^2-3)$.

{\bf Lower bound for $g_+$.}
A collision $h_+(u) = h_+(v)$ for distinct $u,v \in \{a,b\}^*$ implies group relation $W \equiv I \pmod p $ of length at most $\ell = |u| + |v|$, where $W = U V^{-1}$ with $U = u(A, B_+)$ and $V = v(A, B_+)$. Indeed, $W = w(A, B_+)$, where $w = uv^{-1}$ reduces to a nonempty word of length at most $\ell$ and of the same parity as $\ell$.
It follows that $g_+ \geqslant g \geqslant \log_\rho(4p^2-3)$.

{\bf Lower bound for $g_-$.}
Let $u, v \in \{a,b\}^*$ be distinct of total length $\ell = |u| + |v|$. A collision $h_-(u) = h_-(v)$ implies group relation $W \equiv I \pmod p $ of length at most $\ell$, where $W = U V^{-1}$ with $U = u(A, B_-)$ and $V = v(A, B_-)$.
As above, the reduced word representing $W$ is nonempty and its length has the same parity as $\ell$. Then Lemmas~\ref{lem:growth} and~\ref{lem:trace} give
\[
T_\ell := 2\eta^\ell \geqslant |\tr W|\geqslant
\begin{cases}
4p^2-2, & \ell \text{ even},\\
8p^2-2, & \ell \text{ odd}.
\end{cases}
\]
We note that $T_\ell < 4p^2 - 2$ for $\ell < \log_\eta(2p^2-1)$, which would cause a contradiction with the above. Hence $g_- \geqslant \log_\eta(2p^2-1)$.

{\bf Lower bounds for 256-bit primes.}
For any 256-bit prime $p$, we have
$S_{402} < 4p^2-2$ and $S_{403} < 8p^2-2$.
Similarly, $T_{536} < 4p^2-2$ and
$T_{537} < 8p^2-2$.
Hence $g_+ \geqslant g \geqslant 404$ and
$g_- \geqslant 538$.

For $p = 2^{256}-36113$, we further have
$S_{404} < 4p^2-2$ and $S_{405} < 8p^2-2$,
as well as $T_{540} < 4p^2-2$ and
$T_{541} < 8p^2-2$.
Hence $g_+ \geqslant g \geqslant 406$ and
$g_- \geqslant 542$.

{\bf Upper bounds for $g_\pm$.}
The group $\SL_2(\F_p)$ has order $N = p(p^2 - 1)$. Suppose no positive collision of total length at most $1532$ exists. Then all positive words of length at most $766$ evaluate to pairwise distinct group elements, forming a subset $S \subset \SL_2(\F_p)$ of cardinality $|S| = 2^{767} - 1$. Moreover, $S \cap S^{-1} = \{I\}$, as an equality $U = V^{-1}$ with $U, V \neq I$ would imply the forbidden relation $UV = I$ with $|U| + |V| \leqslant 1532$. Therefore,
\[
|S \cup S^{-1}| = 2|S| - 1 = 2^{768} - 3.
\]
However, $2^{768} - 3 > p(p^2 - 1) = N$. Indeed, $p(p^2 - 1) = p^3-p < 2^{768} - p < 2^{768} - 3$. This contradicts the pigeonhole principle. Thus, $g_\pm \leqslant 1532$. If both colliding words are required to be nonempty, evaluating the $2^{768} - 2 > N$ nonempty words of length up to $767$ guarantees a collision of total length at most $1534$.

{\bf Upper bound for $g$.}
The certificate in Appendix~\ref{app:certificate} constructs an explicit cyclically reduced word of length $578$ in $\{A^{\pm1}, L^{\pm1}\}$ and verifies via direct matrix multiplication that it evaluates to $I \pmod p$ for $p = 2^{256} - 36113$. It follows that $g \le 578$.
\end{proof}

\section{Upper bounds on the girth of the Cayley graph for different values of $p$}

For the following prime numbers $p$, relations in the group generated by the pair of matrices $(A, B_+)$ over $\F_p$ were found by  ChatGPT Astra 6.2. The lengths of these relations represent upper bounds on the girth of the corresponding Cayley graphs.

\begin{table}[ht]
\centering
\begin{tabular}{cc@{\hspace{1.5cm}}cc}
\hline
$p$ & length & $p$ & length \\
\hline
$2^{256}-36827$ & 608 & $2^{256}-35637$ & 590 \\
$2^{256}-36777$ & 604 & $2^{256}-35619$ & 576 \\
$2^{256}-36729$ & 594 & $2^{256}-35145$ & 588 \\
$2^{256}-36413$ & 602 & $2^{255}+443$   & 602 \\
$2^{256}-36293$ & 598 & $2^{255}+333$   & 608 \\
$2^{256}-36113$ & 578 & $2^{255}+275$   & 606 \\
$2^{256}-36107$ & 594 & $2^{255}+141$   & 608 \\
$2^{256}-35787$ & 598 & $2^{255}+95$    & 610 \\
\hline
\end{tabular}
\caption{Relation lengths found for various prime numbers $p$.}
\label{tab:relations}
\end{table}

We note that we let Astra work on $p=2^{256}-36113$ for 24 hours compared to just a couple of hours for other primes in the table.


















\section{Appendix A: Explicit relation on group generators}\label{app:certificate}

The following self-contained Python program verifies the relation underlying Theorem~\ref{thm:main}, part {\bf (b)}.

Let $u$ be the 289-letter word given below. The relation is $u\bar u$, where $\bar u$ is obtained by replacing each letter of $u$ by its inverse, in the same order.

\begin{Verbatim}[fontsize=\scriptsize]
p = 2**256 - 36113

# Lowercase a and l denote the inverses of A and L.
half = (
    "LaaLaLAAALAAAlALLAAALALAAlALaalaalALAllALLAllAAAlAAlalALLLLLalll"
    "ALaallaalAllaalllaaLLAlALAALLAllalaLaLaLaLAllAlaallALLLLALaaaall"
    "lllaalaLAAAlAlAlAlALaalALalallAAAALLaLallAAllllAllllllaLaLaLalal"
    "lALLAALAlALLaalllaallAlaallaaLAlllaLLLLLAlalAAlAAAllALLAllALAlaa"
    "laaLAlAALALAAALLAlAAALAAALaLaaLAA"
)
word = half + half.swapcase()

assert len(word) == 578 and set(word) <= set("ALal")
assert all(x.swapcase() != y for x, y in zip(word, word[1:] + word[:1]))

# Start at the identity and multiply on the right by each letter.
a, b, c, d = 1, 0, 0, 1
for letter in word:
    k = 2 if letter.isupper() else -2
    if letter.upper() == "A":
        b, d = b + k*a, d + k*c
    else:
        a, c = a + k*b, c + k*d

assert (a % p, b % p, c % p, d % p) == (1, 0, 0, 1)
\end{Verbatim}

\section{Appendix B: Algorithm for finding collisions}\label{app:algorithm}

Recall that $A=\bigl(\begin{smallmatrix}1&2\\0&1\end{smallmatrix}\bigr)$,
$L=\bigl(\begin{smallmatrix}1&0\\2&1\end{smallmatrix}\bigr)$ and
$\Hgrp=\langle A,L\rangle\le\SL_2(\Z)$. Let $\sigma$ invert each letter of a word
without changing their order, and put $J=\mathrm{diag}(1,-1)$. If a word $w(A, L)$ produces a
matrix $M$, then $\sigma(w)$ produces the matrix $JMJ$. Since $\det(MJ)=-1$, the
Cayley--Hamilton theorem gives
\begin{equation}\label{eq:sym}
  \bigl(w\,\sigma(w)\bigr)(A,L)=(MJ)^2=I+(M_{11}-M_{22})\,MJ .
\end{equation}
Hence $w\,\sigma(w)\equiv I\Mod{p}$ exactly when $p\mid (M_{11}-M_{22})$.
Algorithm~\ref{alg:A3} constructs such an $M\in\Hgrp$ \emph{directly}, with
$M_{11}-M_{22}=4pj$ for a prescribed $j\neq0$. It then recovers the word that produces
$M$ and shortens the relation by two changes of generators.

\begin{algorithm}[ht]
\renewcommand{\thealgorithm}{3}
\caption{Symmetric words from modular square roots}\label{alg:A3}
\begin{algorithmic}[1]
\Require odd prime $p$; integer $j\neq0$; integer $N\neq0$ with known factorization
\Ensure  a certified cyclically reduced word $v$ in $A^{\pm1},L^{\pm1}$ with
         $v(A,L)\equiv I\Mod{p}$, or \textsc{fail}
\State $D_j\gets(2pj)^2+1$
\State $\mathcal R\gets\Call{SqrtMod}{D_j,\;4|N|,\;1-2pj}$
       \Comment{all $z$ with $z^2\equiv D_j \Mod{4|N|}$, $z\equiv1-2pj\Mod 4$}
\State $v_{\mathrm{best}}\gets\textsc{fail}$
\For{each root $z\in\mathcal R$}
  \State $a\gets$ the representative of $z+2pj \bmod 4|N|$ in $(-2|N|,\,2|N|]$
  \State $d\gets a-4pj$
  \State $M\gets\begin{pmatrix} a & (ad-1)/(2N)\\ 2N & d\end{pmatrix}$
         \Comment{$M\in\Hgrp$ and $M_{11}-M_{22}=4pj$}
  \State $w\gets\Call{RecoverWord}{M}$
  \State $v\gets w\,\sigma(w)$ \Comment{$v(A,L)\equiv I \Mod{p}$ by \eqref{eq:sym}}
  \For{$(\alpha,\beta)\in\bigl\{(A,L),\;(A,A\inv L),\;(A\inv L,A)\bigr\}$}
    \State $v'\gets\Call{CyclicReduce}{v[A\mapsto\alpha,\;L\mapsto\beta]}$
           \Comment{inverse letters map to inverse words}
    \If{$\Call{Certify}{v',p}$ \textbf{and} ($v_{\mathrm{best}}=\textsc{fail}$ \textbf{or} $|v'|<|v_{\mathrm{best}}|$)}
      \State $v_{\mathrm{best}}\gets v'$
    \EndIf
  \EndFor
\EndFor
\State \Return $v_{\mathrm{best}}$
\end{algorithmic}
\end{algorithm}

In line~10, $AL^{-1}$ denotes the two-letter word $A\cdot L^{-1}$, not $(AL)^{-1}$. The subroutines are given in
Algorithm~\ref{alg:A3-sub}. \textsc{RecoverWord} is the row reduction from the
introduction. It records each step as a power of a generator, and every
quotient is uniquely defined because $x$ is odd and $y$ is even.

\begin{algorithm}[ht]
\renewcommand{\thealgorithm}{3a}
\caption{Subroutines for Algorithm~\ref{alg:A3}}\label{alg:A3-sub}
\begin{algorithmic}[1]
\Function{SqrtMod}{$D,\;4|N|,\;r$}
  \LineComment{for odd $N$; for even $N$ use the $2$-power factor of $4|N|$ in place of $4$}
  \For{each prime power $q^e\,\|\,N$}
    \State $\mathcal R_{q}\gets\{\,z \bmod q^e : z^2\equiv D\Mod{q^e}\,\}$
           \Comment{Tonelli--Shanks and Hensel lifting}
  \EndFor
  \State \Return $\bigl\{\,z \bmod 4|N| : z\equiv r\Mod 4,\ z\bmod q^e\in\mathcal R_q\ \forall\,q^e\|N\,\bigr\}$
         \Comment{CRT}
\EndFunction
\Statex
\Function{RecoverWord}{$M$} \Comment{$M\in\Hgrp$; returns the reduced word of $M$}
  \State $\begin{pmatrix}x&b\\y&d\end{pmatrix}\gets M$;\quad $w\gets$ empty word
  \While{$y\neq0$}
    \If{$|x|>|y|$}
      \State $q\gets\operatorname{round}\bigl(x/(2y)\bigr)$;\quad
             $(x,b)\gets(x-2qy,\;b-2qd)$;\quad $w\gets w\,A^{q}$
             \Comment{$M\gets A^{-q}M$}
    \Else
      \State $q\gets\operatorname{round}\bigl(y/(2x)\bigr)$;\quad
             $(y,d)\gets(y-2qx,\;d-2qb)$;\quad $w\gets w\,L^{q}$
             \Comment{$M\gets L^{-q}M$}
    \EndIf
  \EndWhile
  \Assert $x=d=1$ \Comment{forced by $\det=1$ and the diagonal congruences}
  \State \Return $w\,A^{b/2}$
\EndFunction
\Statex
\Function{CyclicReduce}{$v$}
  \State cancel adjacent pairs $s\,s^{-1}$ in $v$ until none remain
  \While{$|v|>1$ \textbf{and} the last letter of $v$ is the inverse of the first}
    \State delete the first and the last letter of $v$ \Comment{conjugation; preserves $\equiv I$}
  \EndWhile
  \State \Return $v$
\EndFunction
\Statex
\Function{Certify}{$s_1\cdots s_\ell,\;p$}
  \If{$\ell=0$ \textbf{or} $s_{i+1}=s_i^{-1}$ for some $i\in\Z/\ell$}
    \Return \textbf{false}
  \EndIf
  \State $P_0\gets I$
  \For{$i=1,\dots,\ell$}
    \State $P_i\gets P_{i-1}\,s_i \bmod p$
  \EndFor
  \State \Return $P_\ell=I$ \textbf{and} $P_0,\dots,P_{\ell-1}$ are pairwise distinct
         \Comment{a simple $\ell$-cycle}
\EndFunction
\end{algorithmic}
\end{algorithm}

\begin{proposition}\label{prop:A3}
Every matrix $M$ formed in Algorithm~\ref{alg:A3} lies in $\Hgrp$ and satisfies
$M_{11}-M_{22}=4pj$. Consequently every candidate $v'$ satisfies
$v'(A,L)\equiv I\Mod{p}$.
\end{proposition}

\begin{proof}
\emph{Integrality.} We have $a\equiv z+2pj \Mod{4|N|}$, and
\[
  ad-1=(a-2pj)^2-D_j\equiv z^2-D_j\equiv0\Mod{4|N|}.
\]
Hence $(ad-1)/(2N)$ is an \emph{even} integer.

\emph{Membership in $\Hgrp$.} Since $z\equiv1-2pj\Mod 4$, we get $a\equiv1$ and
$d=a-4pj\equiv1\Mod 4$. Both off-diagonal entries are even, and
$\det M=ad-(ad-1)=1$. By Sanov's criterion, $M\in\Hgrp$.

\emph{The relation.} $M_{11}-M_{22}=a-d=4pj$, so $p\mid M_{11}-M_{22}$, and
\eqref{eq:sym} gives $v(A,L)\equiv I\Mod{p}$.

\emph{The substitutions.} Put $C=\bigl(\begin{smallmatrix}1&1\\0&1\end{smallmatrix}\bigr)$,
$S=\bigl(\begin{smallmatrix}0&1\\1&0\end{smallmatrix}\bigr)$ and $V=v(A,L)$. Then
$CAC^{-1}=A$ and $CLC^{-1}=-AL^{-1}$, while conjugation by $S$ exchanges $A$ and $L$. Hence
\[
  v(A,\,AL^{-1})=(-1)^{n_L}\,CVC^{-1},\qquad
  v(AL^{-1},\,A)=(-1)^{n_A}\,(CS)\,V\,(CS)^{-1},
\]
where $n_A,n_L$ count the letters $A^{\pm1}$, $L^{\pm1}$ in $v$. In
$v=w\,\sigma(w)$ every letter type occurs an even number of times, so both
signs are $+1$. Both substituted words therefore evaluate to conjugates of
$V\equiv I$. \textsc{CyclicReduce} only applies free cancellation and
conjugation, which preserves this.
\end{proof}

\begin{remark}[Generating many roots]
Choose $N$ divisible by several small primes $q$ at which $D_j$ is a nonzero
square. Each such prime contributes two sign choices of the root, so $N$ with
$k$ such prime factors yields $2^k$ roots $z$. Roots are prioritized using
estimates of the first few quotients $q$ in \textsc{RecoverWord}. Every
retained word is checked by \textsc{Certify}, i.e.\ by exact multiplication.
\end{remark}

\paragraph{The length-$578$ example.}
For $p=2^{256}-36113$ take $j=-2$ and $N=p+808637064617095814$, which is odd.
A root of $z^2\equiv D_j\Mod N$ is
\[
  z_0=20986927722711579315884841880553668512173741434878692694228144303692618944200 .
\]
Lift it to the root $z\equiv z_0\Mod N$, $z\equiv1-2pj\Mod 4$. Then
\textsc{RecoverWord} returns a half-word $w$ of length $289$. The three
substitutions give cyclically reduced relations of lengths
\[
  (A,L)\colon 578,\qquad (A,AL^{-1})\colon 686,\qquad (AL^{-1},A)\colon 676 .
\]
The shortest one passes \textsc{Certify}, visiting $578$ distinct vertices
before returning to $I$. Its integer trace is $2+64p^2$, so $g\le578$.

\section{Disclosure of AI use}

Preparation of this paper involved chats with ChatGPT Astra 6.2, but the authors  verified all the computations, reviewed and edited the content as needed and take full responsibility for the content of the paper.


\begin{thebibliography}{9}
\small

\bibitem{BG}
J. Bourgain, A. Gamburd, {\it Uniform expansion bounds for Cayley
graphs of $SL_2(\F_p)$}. Ann. of Math. (2) {\bf 167} (2008),  625--642.

\bibitem{BSV}
L.~Bromberg, V.~Shpilrain, and A.~Vdovina,
\emph{Navigating in the Cayley graph of $\SL_2(\F_p)$ and applications to hashing},
Semigroup Forum \textbf{94} (2017), 314--324.
\href{https://arxiv.org/abs/1409.4478}{arXiv:1409.4478}.

\bibitem{champ}
A.~Demin, A.~Ovchinnikov, and V.~Shpilrain, \emph{CHAMP: Cayley HAshing with Matrix Products}, preprint, 2026.
\url{https://eprint.iacr.org/2026/2515}.

\bibitem{H}
H. A. Helfgott,{\it Growth and generation in $SL_2(\Z/p\Z)$} Ann. of
Math. (2) {\bf 167} (2008),  601--623.

\bibitem{Kuramitsu}
K. Kuramitsu, Y. Aikawa, T. Takagi, {\it Generalized Z\'emor Hash Functions:
A Coset-Based Lifting Attack and Collision-Free Bounds from Matrix-Norm Growth}, in:
Cryptography and Coding (IMACC 2026), Lecture Notes Comp. Sci. {\bf 17350} (2027).

\bibitem{Margulis}
G. Margulis, {\it Explicit constructions of graphs without short cycles and low density codes}, Combinatorica {\bf 2} (1982), 71--78.

\bibitem{McKemmie2}
E. McKemmie, {\it Bounding the security of the Bromberg-Shpilrain-Vdovina hash
function}, preprint. \url{https://eprint.iacr.org/2026/2851}

\bibitem{Mullan}
C.~Mullan and B.~Tsaban,
\emph{$\SL_2$ homomorphic hash functions: Worst case to average case reduction and short collision search},
Des. Codes Cryptogr. \textbf{81} (2016), 83--107.

\bibitem{Sanov}
I.~N.~Sanov,
\emph{A property of a representation of a free group},
Doklady Akad. Nauk SSSR (N.S.) \textbf{57} (1947), 657--659.

\bibitem{survey}
V.~Shpilrain,
\emph{Girth of the Cayley graph and Cayley hash functions},
London Math. Soc. Newsletter \textbf{514} (2025), 27--30.

\bibitem{Slaughter}
F.~Slaughter,
\emph{CHAMPing at the bit: Short square-root collisions for two-generator Cayley hashes},
Cryptology ePrint Archive, Report 2026/2713, 2026.
\url{https://eprint.iacr.org/2026/2713}.

\bibitem{TZ}
J.-P. Tillich and G. Z\'emor, {\it Hashing with $SL_2$}, in CRYPTO
1994, Lecture Notes  Comp. Sci. {\bf 839} (1994), 40--49.

\bibitem{Zemor}
G. Z\'emor, {\it  Hash functions and graphs with large girths},  in: Eurocrypt'91, Lecture Notes in Comput. Sci. {\bf 547} (1991), 508--511.


\end{thebibliography}
\end{document}